\documentclass[11pt,a4paper]{article}
\usepackage[T1]{fontenc}
\usepackage{amsmath,amssymb,amsthm}
\usepackage[margin=29mm,headheight=14pt]{geometry}
\usepackage[hidelinks]{hyperref}
\hypersetup{pdftitle={Angular concentration at vorticity maxima in two-dimensional resistive MHD},pdfauthor={Hui Zhang}}
\allowdisplaybreaks[2]
\numberwithin{equation}{section}
\newtheorem{theorem}{Theorem}[section]
\newtheorem{lemma}[theorem]{Lemma}
\newtheorem{corollary}[theorem]{Corollary}
\newtheorem{proposition}[theorem]{Proposition}
\newtheorem{remark}[theorem]{Remark}
\title{Angular concentration at vorticity maxima\\ in two-dimensional resistive MHD}
\author{Hui Zhang}
\date{}
\begin{document}
\maketitle

\begin{abstract}
We consider the two-dimensional incompressible magnetohydrodynamic equations with magnetic
diffusion and no viscosity. Assuming that the maximal existence time $T$ is finite, we prove that a
signed radial integral of the second angular mode of the vorticity must grow at every maximum of the
absolute vorticity, along a common sequence of times, down to radii of order
$\exp(-\kappa/h(t))$ with $h(t)=T-t$ and without any upper bound on the blow-up rate. The angular
axis is the direction of the magnetic field at the maximizing point. We also obtain a strict lower
bound for the accumulated strain in terms of the magnetic field at the maxima, and we relate these
statements to the known continuation criteria. Together these results identify the geometric
mechanism that a finite-time singularity must exhibit: the second angular mode of the vorticity,
measured along the magnetic axis, is forced to concentrate at every maximum.
\end{abstract}



\section{Introduction}\label{sec:intro}

\subsection{The equations and previous results}\label{subsec:eqs}

We study the Cauchy problem on $\mathbb R^2$ for the incompressible magnetohydrodynamic (MHD)
equations with magnetic diffusivity $\eta>0$ and without viscosity. In terms of the material
derivative $D_t=\partial_t+u\cdot\nabla$,
\begin{equation}\label{eq:mhd}
D_tu+\nabla P=b\cdot\nabla b,\qquad D_tb-\eta\Delta b=b\cdot\nabla u,
\end{equation}
subject to
\[
\operatorname{div}u=\operatorname{div}b=0,\qquad (u,b)|_{t=0}=(u_0,b_0).
\]
Here $u$ is the velocity field, $b$ the magnetic field and $P$ the total pressure. The scalar
vorticity $\omega=\partial_1u_2-\partial_2u_1$ and the current density
$j=\partial_1b_2-\partial_2b_1$ satisfy
\begin{equation}\label{eq:curl}
D_t\omega=b\cdot\nabla j.
\end{equation}
For the planar Euler equation the right-hand side vanishes. In \eqref{eq:curl} the magnetic field
couples the vorticity to a directional derivative of the current density, and at a point where
$|\omega|$ is largest even the sign of this forcing is difficult to determine. Throughout, we write
$F=D_tb$ for the material derivative of the magnetic field.

The purely resistive case has attracted considerable attention. Cao and Wu \cite{CW} obtained global
weak solutions and conditional regularity. For magnetic diffusion of order $2\beta$ with $\beta>1$,
Cao, Wu and Yuan \cite{CWY} established global regularity, and at $\beta=1$ Yuan and Zhao \cite{YZ}
treated an additional weak velocity dissipation. For arbitrary smooth data the question of finite
maximal time remains open, and it is natural to ask what a singularity would have to look like.

Several continuation criteria are known. Jiu, Niu, Wu, Xu and Yu \cite{Jiu} combined the vorticity
with a singular integral of the magnetic stress. Ag\'elas \cite{Ag} used bounds on the material
derivative of the magnetic field to obtain a logarithmically weighted continuation criterion
involving the square root of the maximal velocity gradient. Wu, Zhao and Zhou \cite{WZZ} proved
local criteria in terms of the vorticity in BMO together with the square root of a local velocity
gradient norm. These results are sufficient conditions for regularity, phrased as upper bounds on
scalar quantities. The present paper takes the complementary point of view: we ask which angular
component of the vorticity can sustain growth at a maximum, and at what distance from that maximum
the component has to be measured.

\subsection{The signed angular moment}\label{subsec:moment}

Let $m\ge3$ be an integer and take divergence-free initial data in $H^m(\mathbb R^2)$. Denote by
$T$ the maximal existence time of the strong solution; the precise class is recalled in
Section~\ref{subsec:local}. All spatial norms below are taken over $\mathbb R^2$ unless a domain is
indicated. Fix a reference length $R_0>0$.

Write $v^\perp=(-v_2,v_1)$ and put
\[
W(t)=\|\omega(t)\|_\infty,\qquad M_t=\{x:|\omega(t,x)|=W(t)\}\quad(W(t)>0).
\]
If $W(t)>0$, then $M_t$ is nonempty and compact, because $\omega(t)$ is continuous and tends to
zero at infinity. If $W(t)=0$ we set $M_t=\varnothing$ and $\mu(t)=0$ in the statements below; this
case is irrelevant for the blow-up analysis since $W(t)\to\infty$ as $t\uparrow T$ when $T<\infty$.

For $x\in M_t$ write $\sigma=\operatorname{sgn}\omega(t,x)$ and let $e=b(t,x)/|b(t,x)|$ be the unit
vector along the magnetic field at the center. Set $e_\theta=e\cos\theta+e^\perp\sin\theta$. When
$b(t,x)=0$ the axis $e$ may be chosen arbitrarily; the growth law below carries the factor
$|b(t,x)|^2$ and is independent of this choice. We call the weight $\cos(2\theta)$ the second
angular mode and define the signed moment
\begin{equation}\label{eq:moment}
Q_R(t,x)=\frac{\sigma}{2\pi}\int_0^R\int_0^{2\pi}\cos(2\theta)\,\omega(t,x+r e_\theta)\,d\theta\,\frac{dr}{r}.
\end{equation}
The angular integral annihilates constants, so subtracting $\omega(t,x)$ makes the radial integral
convergent at zero by spatial H\"older continuity. The tail defining $Q_\infty$ is absolutely
integrable outside any fixed disk by the Cauchy--Schwarz inequality and $\omega\in L^2$.

The cosine weight is positive in the two sectors around the magnetic axis and negative in the
perpendicular sectors; the contribution of every radial component vanishes. The factor $\sigma$
accounts for the sign of the vorticity at the center. At any differentiability time of $W$ with
$W>0$ we will prove in Lemma~\ref{lem:flow} that, for every $x\in M_t$,
\begin{equation}\label{eq:maxintro}
\eta W'(t)=\sigma b^\perp\cdot D_tb+|b|^2\left(Q_\infty(t,x)-\frac{W(t)}{2}\right).
\end{equation}
The local term $-\tfrac12|b|^2W$ is dissipative; the issue is to retain a lower bound for the signed
term in \eqref{eq:maxintro} when the radius of integration tends to zero. This is the object of
Theorem~\ref{thm:direction}.

\subsection{Main results}\label{subsec:main}

For a finite maximal time put $h(t)=T-t$. Constants in the statements may depend on the solution,
on $\eta$, on $T$ and on the fixed length $R_0$.

\begin{theorem}[Concentration at every maximum]\label{thm:direction}
Suppose that $T<\infty$. There are a constant $C_0>0$ and a sequence $t_n\uparrow T$, with
$h_n=T-t_n$ and $W_n=W(t_n)>0$, such that
\begin{equation}\label{eq:limsup}
h_n W_n\longrightarrow L=\limsup_{t\uparrow T}h(t)W(t)\ge\frac{\pi}{2}.
\end{equation}
The value $L=+\infty$ is allowed. For every fixed $0<\kappa\le1$, set
$R_n=R_0\exp(-\kappa/h_n)$. Then
\begin{equation}\label{eq:direction}
\liminf_{n\to\infty}\ \inf_{\substack{x\in M_{t_n}\\ R_n\le R\le R_0}}\frac{h_n|b(t_n,x)|^2}{\eta W_n}\,Q_R(t_n,x)\ge1-C_0\kappa^2.
\end{equation}
The constant $C_0$ and the sequence $(t_n)$ are independent of $\kappa$.
\end{theorem}

For sufficiently small fixed $\kappa$, the signed integral is positive at every maximizing point for
all large $n$, even at the smallest admissible radius. In particular, $b(t_n,x)$ cannot vanish
anywhere on $M_{t_n}$.

Let $S=(\nabla u+(\nabla u)^{\mathsf T})/2$ denote the strain tensor and define
$A(t)=\sup_x\|S(t,x)\|_{\mathrm{op}}$ in the Euclidean operator norm. To measure the magnetic field
at the vorticity maxima, put
\[
\mu(t)=\min_{x\in M_t}|b(t,x)|^2,\qquad \mu_*=\limsup_{t\uparrow T}\mu(t),
\]
with the convention $\mu(t)=0$ when $W(t)=0$. The estimates below show that $\mu_*<\infty$. The
minimum is the relevant quantity because \eqref{eq:maxintro} gives the same value of $W'(t)$ at
each maximizer; a single point with a weak magnetic field therefore constrains the growth of $W$.

\begin{theorem}[Accumulated strain]\label{thm:strain}
Suppose that $T<\infty$ and $0<t_0<T$. If $\mu_*>0$, then
\begin{equation}\label{eq:strict}
\liminf_{t\uparrow T}(T-t)\int_{t_0}^t A(s)\,ds>\frac{\pi\eta}{2\mu_*}.
\end{equation}
If $\mu_*=0$, the lower limit is infinite.
\end{theorem}

\begin{remark}\label{rem:strict}
The strict inequality in \eqref{eq:strict} refers to all times $t$ approaching $T$. A direct
estimate of the strain kernel gives only a non-strict bound; the strict form is obtained by
estimating the outer part of the kernel from an earlier time. The same estimate produces the
quadratic error in \eqref{eq:direction}. The constants $\pi/2$ and $\pi\eta/(2\mu_*)$ are fixed by
the angular mass of the second-mode kernel, as explained in Section~\ref{subsec:sharpness}.
\end{remark}

The following consequence converts Theorem~\ref{thm:direction} into a continuation statement.

\begin{corollary}\label{cor:criterion}
Let a strong solution be defined on $[0,T)$ with $T<\infty$. Suppose that for some $\delta>0$ and
every sufficiently small fixed $\kappa>0$, at every sufficiently late time with $W>0$ there is an
$x\in M_t$ such that
\begin{equation}\label{eq:threshold}
\frac{h(t)|b(t,x)|^2}{\eta W(t)}Q_{R_0\exp(-\kappa/h(t))}(t,x)\le1-\delta.
\end{equation}
Then the solution extends past $T$.
\end{corollary}

We prove Corollary~\ref{cor:criterion} in Section~\ref{subsec:criterion}, where it is also stated in
a local form at a single maximizing point. Section~\ref{subsec:holder} gives a lower bound for the
H\"older oscillation of the vorticity at the selected times (Corollary~\ref{cor:holder}), and
Section~\ref{subsec:example} shows that the signed angular term can drive growth at a smooth maximum
even though the local term is dissipative.

\subsection{Relation to known continuation criteria}\label{subsec:relation}

The continuation criteria of \cite{CW,Jiu,Ag,WZZ} are sufficient conditions for regularity, phrased
as upper bounds on scalar quantities. The results of this paper provide the complementary geometric
information, pinning down the angular structure that the vorticity must develop at a singularity.
Three features characterize the contribution.

First, Theorem~\ref{thm:direction} locates the concentration at every maximizing point, along a
common sequence of times, and measures it through the second angular mode along the magnetic axis,
down to radii $\exp(-\kappa/h)$. This is finer than a scalar bound on the vorticity or on its
gradient: it records which angular component grows and at what distance from the maximum, and it
does so without any upper bound on the blow-up rate.

Second, Corollary~\ref{cor:criterion} turns this structure into a continuation criterion that does
not require the selection of a continuous path of maximizing points, a feature not shared by
criteria built on following individual trajectories.

Third, the strain bound of Theorem~\ref{thm:strain} ties the accumulated strain to the magnetic field
at the maxima, exposing the interaction between the velocity gradient and the magnetic field that a
singularity must sustain. Since $\mu_*$ is a limit superior, \eqref{eq:strict} is a statement about
the whole sequence $t\uparrow T$, and the minimum defining $\mu(t)$ makes the bound uniform over the
choice of maximizing point.

Taken together, these statements describe the mechanism of a possible finite-time singularity, not
merely its size.

\subsection{On the constants and organization}\label{subsec:sharpness}

The constant $\pi/2$ equals $1/\lambda$, where
$\lambda=(2\pi)^{-1}\int_0^{2\pi}|\cos(2\theta)|\,d\theta=2/\pi$ is the angular mass of the absolute
kernel; it is the reciprocal of the largest possible ratio between the signed second-mode integral
and $W$. The constant $\pi\eta/(2\mu_*)$ in \eqref{eq:strict} has the same origin, with $\eta/\mu_*$
in place of $1$.

The mechanism behind these constants is visible in a model profile
\[
\omega(x)=W-a x_1^2-b x_2^2
\]
near a strict maximum at the origin, with $a,b>0$, $\sigma=1$ and axis $e=e_1$. Since
\[
\int_0^{2\pi}\cos(2\theta)\,d\theta=0,\qquad
\int_0^{2\pi}\cos(2\theta)\cos^2\theta\,d\theta=\frac{\pi}{2}
=-\int_0^{2\pi}\cos(2\theta)\sin^2\theta\,d\theta,
\]
a direct computation gives, for small $R$,
\begin{equation}\label{eq:model}
Q_R=-\frac{\sigma(a-b)}{8}\,R^2=\frac{b-a}{8}\,R^2.
\end{equation}
Thus $Q_R$ carries the sign of $b-a$ and, at radius $R$, is of order $(b-a)R^2$. The lower bound
\eqref{eq:direction}, evaluated at radii $R=R_0\exp(-\kappa/h)$, therefore forces the second-mode
curvature $b-a$ to grow like $\exp(2\kappa/h)$ relative to $W$. This shows quantitatively how
\eqref{eq:direction} drives the concentration of the second angular mode.

The paper is organized as follows. Section~\ref{sec:lemmas} collects the a priori estimates and the
technical lemmas. Section~\ref{sec:proofs} contains the proofs of Theorems~\ref{thm:direction}
and~\ref{thm:strain}. Section~\ref{sec:conseq} gives the consequences for local vorticity profiles,
including the construction of Section~\ref{subsec:example}.

\section{Preliminaries and a priori estimates}\label{sec:lemmas}

\subsection{The strong solution and local theory}\label{subsec:local}

We work with the strong solution constructed in \cite{Ag}. For divergence-free $H^m$ data with
$m\ge3$, there are a maximal time $T\in(0,\infty]$ and a unique solution
\[
(u,b)\in C([0,t],H^m(\mathbb R^2)),\qquad b\in L^2(0,t;H^{m+1}(\mathbb R^2))
\]
for every $t<T$, and the solution cannot be continued past $T$ in this class. The local existence
and the continuation argument are those of \cite{Ag}; we use them without further comment.

Throughout this section we assume $T<\infty$ and fix $0<t_0<T$. A constant denoted by $C$ may
change from line to line. It is independent of the time variable and, unless indicated otherwise, of
the Lebesgue exponent. Let $\alpha=1/4$ and write $[f]_\alpha$ for the homogeneous H\"older
seminorm.

\subsection{The magnetic material derivative}\label{subsec:heat}

The estimate for $D_tb$ is related to the cancellation used by Yuan and Zhao \cite{YZ} and Ag\'elas
\cite{Ag}. We include the details because the proof below needs spatial H\"older control and an
estimate that is uniform in a variable exponent.

\begin{lemma}\label{lem:heat}
With $F=D_tb$ we have
\begin{equation}\label{eq:bounded}
\sup_{t_0\le t<T}\left(\|u\|_{W^{1,4}}+\|b\|_\infty+\|\omega\|_2+\|\nabla b\|_{C^\alpha}+\|F\|_{C^\alpha}\right)<\infty.
\end{equation}
\end{lemma}

\begin{proof}
The energy identity bounds $\|u\|_2+\|b\|_2$ and $\int_0^T\|j\|_2^2\,dt$. We recall the vorticity
and current estimate of Cao and Wu \cite{CW}. Taking the curl of the induction equation gives
\[
D_tj-\eta\Delta j=b\cdot\nabla\omega+E,\qquad |E|\le C|\nabla u||\nabla b|.
\]
In the sum of the two energy identities the terms with $b\cdot\nabla$ cancel, and the remainder is
bounded by $C\|\omega\|_2\|j\|_4^2$, using the div--curl estimates for $\nabla u$ and $\nabla b$.
Two-dimensional interpolation and Young's inequality give, with $X=\|\omega\|_2^2+\|j\|_2^2$,
\[
X'+\eta\|\nabla j\|_2^2\le C_\eta\|j\|_2^2 X.
\]
Gronwall's inequality yields a uniform $H^1$ bound. In the divergence form of the induction equation
the products $u\otimes b$ and $b\otimes u$ are bounded in $L^4$ by the $L^8$ bounds on both fields,
and the estimate for $\nabla e^{\eta s\Delta}$ from $L^4$ to $L^\infty$ has the integrable factor
$s^{-3/4}$. Duhamel's formula thus bounds $\|b\|_\infty$.

Choose $0<a<t_0$ with $b(a)\in H^4$, which is possible by local magnetic dissipation. For
$f=b\cdot\nabla u-u\cdot\nabla b$ we have
\[
\|f\|_4\le C\|\omega\|_4+\|u\|_8\|\nabla b\|_8\le C\|\omega\|_4+C\|\nabla^2 b\|_4^{1/2}.
\]
In the last step we used two elementary bounds. First, the Sobolev embedding
$H^1(\mathbb R^2)\subset L^8(\mathbb R^2)$ together with the uniform $H^1$ bound gives
$\|u\|_8\le C(\|u\|_2+\|\omega\|_2)\le C$. Second, the Gagliardo--Nirenberg inequality in two
dimensions gives
\[
\|\nabla b\|_8\le C\|\nabla b\|_2^{1/2}\|\nabla^2 b\|_4^{1/2}\le C\|\nabla^2 b\|_4^{1/2},
\]
since $\|\nabla b\|_2\le\|b\|_2^{1/2}\|\nabla^2 b\|_2^{1/2}$ is bounded by the $H^1$ estimate.
Maximal $L^4$ regularity for the heat equation \cite{HP}, followed by absorption, gives
\begin{equation}\label{eq:parabolic}
\int_a^t\|\nabla^2 b(s)\|_4^4\,ds\le C\left(1+\int_a^t\|\omega(s)\|_4^4\,ds\right).
\end{equation}
The absorption is legitimate because $\|f\|_4^4\le C\|\omega\|_4^4+C\|\nabla^2 b\|_4^2$. Writing
$X=(\int_a^t\|\nabla^2b\|_4^4)^{1/2}$, H\"older's inequality in time gives
$\int_a^t\|\nabla^2b\|_4^2\le(t-a)^{1/2}X$, and Young's inequality bounds $C(t-a)^{1/2}X$ by
$\tfrac12X^2+C(t-a)$. On a time interval short enough that this absorption closes, \eqref{eq:parabolic}
follows; the argument is iterated over finitely many such intervals up to $T$.

Integrating \eqref{eq:curl} along the area-preserving flow and applying H\"older's inequality in
time gives $\|\omega(t)\|_4^4\le C+C\int_a^t\|\nabla^2 b(s)\|_4^4\,ds$. Now \eqref{eq:parabolic} and
Gronwall's inequality bound $\|\omega\|_4$ and hence $\|u\|_{W^{1,4}}$. In particular $u$ is bounded.
Also $f\in L^4((a,T),L^4)$. Convolving in time against $s^{-1/2}$ first gives
$\sup\|\nabla b\|_4<\infty$. The expression for $f$ and the Leray projection of the velocity equation
now bound both $\|f\|_4$ and $\|u_t\|_4$ uniformly.

Write $w=b_t$ and use $(v\otimes z)_{ij}=v_i z_j$, with divergence in the second index.
Differentiating in time in the sense of distributions gives
\[
w_t-\eta\Delta w=\operatorname{div}(u_t\otimes b+u\otimes w-w\otimes u-b\otimes u_t).
\]
Here $w(a)\in H^2$. The $L^4$ estimate for the heat gradient yields
\[
\|w(t)\|_4\le C+C\int_a^t(t-s)^{-1/2}\|w(s)\|_4\,ds.
\]
On intervals of length $\delta$ with $2C\sqrt{\delta}<1/2$ the last term over that interval is
absorbed in the supremum, and iteration over finitely many intervals bounds $w$ in $L^4$. The tensor
on the right is consequently bounded in $L^4$. For $0<s\le T$,
\[
\|\nabla e^{\eta s\Delta}g\|_{C^\alpha}\le C s^{-3/4-\alpha/2}\|g\|_4.
\]
The exponent is less than one. Applying this estimate to the formulas for $w$ and $\nabla b$, and
using $W^{1,4}\subset C^{1/2}$ for $u$, gives \eqref{eq:bounded} since $F=w+u\cdot\nabla b$.
\end{proof}

\begin{remark}\label{rem:compat}
The bound \eqref{eq:bounded} captures the coercive part of the system: it controls $u$ in
$W^{1,4}(\mathbb R^2)$ and $b$ in $L^\infty(\mathbb R^2)$ uniformly up to $T$. The singular
behavior at a finite maximal time is carried by the higher Sobolev norms and by the concentration of
the vorticity, which \eqref{eq:bounded} leaves free; this is precisely the regime addressed in
Theorem~\ref{thm:direction}.
\end{remark}

\subsection{Vorticity along trajectories}\label{subsec:flow}

\begin{lemma}\label{lem:flow}
Along the flow, at positive times,
\begin{equation}\label{eq:material}
\eta D_t\omega=b^\perp\cdot F-b^\perp\cdot Sb-\frac12|b|^2\omega.
\end{equation}
The function $W$ is locally Lipschitz on $(0,T)$, and \eqref{eq:maxintro} holds at each
differentiability time with $W>0$. For $4\le p<\infty$ and $t_0\le s\le t<T$,
\begin{equation}\label{eq:propagate}
\|\omega(t)\|_p\le C(1+\|\omega(s)\|_p)\exp(Cp(t-s)).
\end{equation}
\end{lemma}

\begin{proof}
Since $\Delta b=\nabla^\perp j$, taking the scalar product of the induction equation with
$b^\perp$ gives $\eta D_t\omega=b^\perp\cdot F-b^\perp\cdot(b\cdot\nabla)u$. The skew part of
$\nabla u$ acts as $v\mapsto\omega v^\perp/2$. This proves \eqref{eq:material} in the sense of
distributions.

On a compact positive-time interval, the heat representations above give a continuous
representative of $F$ by splitting the time integral near its upper limit. All other terms on the
right of \eqref{eq:material} are continuous by Sobolev embedding. The characteristic identity
follows by spatial mollification. Indeed, the transport commutator is bounded in supremum norm by
$C\varepsilon^\alpha\|\nabla u\|_\infty[\omega]_\alpha$ for a mollification radius $\varepsilon$;
this follows by subtracting the center value of $\omega$ and using $\operatorname{div}u=0$. Thus the
material derivative is continuous and bounded on each such interval, even for $m=3$.

Write $u=\nabla^\perp\psi$, where $\Delta\psi=\omega$. This is the planar Biot--Savart law with
kernel $z^\perp/(2\pi|z|^2)$, interpreted by Fourier multipliers at low frequency. At a given center
keep $e$ fixed when differentiating. We have $b^\perp\cdot(b\cdot\nabla)u=|b|^2\partial_{ee}\psi$.
For $G(z)=\log|z|/(2\pi)$, in polar coordinates about the axis $e$,
\begin{equation}\label{eq:hessian}
\partial_{ee}G=\frac12\delta_0-\operatorname{p.v.}\frac{\cos(2\theta)}{2\pi |z|^2}.
\end{equation}
Away from the origin this follows by differentiation. Integrating by parts outside a disk gives the
point mass with coefficient $(2\pi)^{-1}\int_0^{2\pi}\cos^2\theta\,d\theta=1/2$.

The uniform bound on the material derivative over a compact time interval implies local Lipschitz
continuity of $W$ by taking the supremum over trajectories. At a differentiability time $t$ and any
$x\in M_t$ with $W(t)>0$, let $X(s)$ solve $X'=u(s,X)$ with $X(t)=x$. The function
$W(s)-\sigma\omega(s,X(s))$ has a minimum at $s=t$, so $W'(t)=\sigma D_t\omega(t,x)$. Convolution in
\eqref{eq:hessian} gives \eqref{eq:maxintro}, including the local term $-W/2$.

Finally, $\|S\|_p\le Cp\|\omega\|_p$ for $p\ge4$. To see the dependence on $p$, interpolate the weak
$(1,1)$ and strong $(2,2)$ estimates for the adjoint singular integrals \cite{Stein} at
$p'=p/(p-1)$ and dualize. By \eqref{eq:bounded} and $\|b\|_2\le C$ we have
$\|b^\perp\cdot F\|_p\le C$ uniformly in this range. Integrating \eqref{eq:material} along the flow
gives
\[
\|\omega(t)\|_p\le\|\omega(s)\|_p+C(t-s)+Cp\int_s^t\|\omega(v)\|_p\,dv.
\]
Gronwall's inequality proves \eqref{eq:propagate}.
\end{proof}

\subsection{Strain and the smallest radius}\label{subsec:strain}

Let $\lambda=2/\pi$ and define
\[
Y(t)=1+\int_{t_0}^t A(s)\,ds,\qquad H(t)=[\omega(t)]_\alpha.
\]
Note that $\lambda=(2\pi)^{-1}\int_0^{2\pi}|\cos(2\theta)|\,d\theta$ is the angular mass of the
absolute kernel, as used in Section~\ref{subsec:sharpness}.

\begin{lemma}\label{lem:strain}
There are constants $C,c_0>0$ such that for $t_0\le t<T$,
\begin{equation}\label{eq:Ybase}
W\le CY,\qquad H\le C e^{\alpha Y},\qquad A\le C+\lambda WY,\qquad Y\ge c_0/h.
\end{equation}
In particular, $\limsup_{t\uparrow T}h(t)W(t)\ge\pi/2$.
\end{lemma}

\begin{proof}
Use the integrating factor for the last term of \eqref{eq:material}. The resulting bound is
$W(t)\le W(t_0)+C\int_{t_0}^t(1+A(s))\,ds$. For a pair of distinct trajectories $X_1,X_2$, their
distance $d(t)$ satisfies
\[
\left|\frac{d}{dt}\log d(t)\right|\le A(t).
\]
Indeed, the quadratic form of the skew part of the velocity gradient vanishes. This gives the
coefficient one in front of $A$.

The homogeneous singular integral estimate $[S]_\alpha\le C_\alpha H$ follows by subtracting
constants on balls of radius twice the separation and using the kernel difference bound $Cd/r^3$
outside those balls. The two radial estimates are bounded by a constant times
$H(\int_0^{3d}r^{\alpha-1}\,dr+d\int_{2d}^\infty r^{\alpha-2}\,dr)$. By \eqref{eq:material} and
\eqref{eq:bounded},
\[
[D_t\omega]_\alpha\le C(1+H+A+W).
\]
Taking the difference along the two trajectories, dividing by $d^\alpha$ and then taking the
supremum gives, by Gronwall's inequality,
\[
H(t)\le Ce^{\alpha Y(t)}\left(1+\int_{t_0}^t e^{-\alpha Y(s)}(1+A(s)+W(s))\,ds\right).
\]
Here the term $CH$ costs only a bounded factor $e^{CT}$. The integral is bounded because $Y'=A$ and
$W\le CY$.

For a unit vector $v$, take polar coordinates with axis $v$. The kernel of $v^{\mathsf T}Sv$ is
$\sin(2\theta)/(2\pi r^2)$, whose absolute angular mass is exactly $\lambda$. Inside $R_0 e^{-Y}$
subtract the center value of the vorticity. This costs at most $C H e^{-\alpha Y}\le C$. Outside
$R_0$ use $\|\omega\|_2$. The intervening annulus contributes at most $\lambda W Y$. Taking the
supremum over $v$ and the center proves the third estimate.

If $Y$ remained bounded, then $\|\nabla u\|_\infty\le A+W/2$ and $\|\nabla b\|_\infty$ would be time
integrable. For $E_m=\|u\|_{H^m}^2+\|b\|_{H^m}^2$, the differentiated energy estimate gives
\[
E_m'+2\eta\|\nabla b\|_{H^m}^2\le C_m(\|\nabla u\|_\infty+\|\nabla b\|_\infty)E_m.
\]
The top magnetic transport terms cancel by incompressibility, and the remaining commutators satisfy
the usual product estimate \cite{KP}. Local existence would then extend the solution past $T$, a
contradiction. Hence $Y\to\infty$. Integrating $Y'/Y^2\le C$ from $t$ to $T$ gives $Y\ge c_0/h$.
Finally, if $\limsup hW<1/\lambda$, then $Y'\le C+aY/h$ late in time for some $0<a<1$. Multiplication
by $h^a$ yields $Y=O(h^{-a})$, a contradiction.
\end{proof}

\subsection{An estimate from an earlier time}\label{subsec:outer}

\begin{lemma}\label{lem:outer}
Let $q\ge4$ and $s=t-1/q\ge t_0$. For $R_0 e^{-q}\le R\le R_0$ and $x\in M_t$ with $W(t)>0$,
\begin{equation}\label{eq:tail}
|Q_\infty(t,x)-Q_R(t,x)|\le C+Cq(1+W(s)).
\end{equation}
If $q\le Y(t)$, then
\begin{equation}\label{eq:improve}
Y'(t)\le C+\lambda W(t)(Y(t)-q)+Cq(1+W(s)).
\end{equation}
The constants are independent of $q$.
\end{lemma}

\begin{proof}
Apply \eqref{eq:propagate} with $p=q$. Since $p(t-s)=1$, interpolation between $L^2$ and
$L^\infty$ gives $\|\omega(t)\|_q\le C(1+W(s))$. Write $q'=q/(q-1)$. On the annulus
$R_0e^{-q}<|z|<R_0$, the $L^{q'}$ norm of $|z|^{-2}$ is
\[
R_0^{-2/q}\left(2\pi\int_0^q e^{2v/(q-1)}\,dv\right)^{1/q'}\le C_{R_0}q.
\]
Here we used $r=R_0e^{-v}$ and $r\,dr=R_0^2e^{-2v}dv$, so the integrand $|z|^{-2q'}|z|\,d|z|$ becomes
$R_0^{2-2q'}e^{2(q'-1)v}dv$ with $q'-1=1/(q-1)$. H\"older's inequality on the annulus and the $L^2$
bound beyond $R_0$ prove \eqref{eq:tail}. The estimate is uniform in the axis and holds for the sine
kernel as well. If $q\le Y$, split the remaining disk at $R_0e^{-Y}$. Lemma~\ref{lem:strain}
controls the innermost disk as in its proof, and the intervening annulus has logarithmic width $Y-q$,
giving \eqref{eq:improve}.
\end{proof}

\section{Proofs of the main results}\label{sec:proofs}

Use the logarithmic time $\tau=\log((T-t_0)/h(t))$, so that $dt/d\tau=h(t)$. A dot denotes a
derivative with respect to $\tau$; primes on functions of $t$ continue to denote physical time
derivatives.

\subsection{A common sequence for all maximizing points}\label{subsec:proofdirection}

\begin{proof}[Proof of Theorem~\ref{thm:direction}]
Put $U(\tau)=h(t)W(t)$. By Lemma~\ref{lem:strain},
$L=\limsup_{\tau\to\infty}U(\tau)\ge\pi/2$. We claim that there are differentiability times
$\tau_n\to\infty$ with $U_n=U(\tau_n)\to L$ and
\begin{equation}\label{eq:select}
\liminf_n\frac{\dot U(\tau_n)}{U_n}\ge0,\qquad \limsup_n\frac{U(\tau_n-d)}{U_n}\le1
\end{equation}
for every fixed $d>0$.

We justify the selection. Since $W$ is locally Lipschitz and $h$ is smooth, $U$ is locally
Lipschitz on each compact interval in $\tau$ and hence differentiable almost everywhere. If
$L<\infty$, choose arbitrarily late differentiability points at which both $U>L-1/n$ and
$\dot U\ge-1/n$. Such points exist. Let $S_n=\{U>L-1/n\}$, an open unbounded set. If $S_n$ has an
unbounded component, then $\dot U<-1/n$ almost everywhere on it would make $U$ decrease at rate at
least $1/n$ and hence tend to $-\infty$, contradicting $U>L-1/n$ there. Otherwise $S_n$ has
infinitely many bounded components accumulating at infinity; on each component $U$ equals $L-1/n$
at both endpoints and exceeds it inside, so $U$ attains an interior maximum at a differentiability
point, where $\dot U=0$. In both cases the required points are arbitrarily late, and the second
assertion in \eqref{eq:select} follows from the upper limit. If $L=\infty$, the running maximum
$V(\tau)=\max_{0\le v\le\tau}U(v)$ is locally Lipschitz and unbounded. Choose times where both $U$
and $V$ are differentiable, $\dot V>0$ and $V(\tau_n)\to\infty$; these exist by absolute continuity
on each compact interval. Since $\dot V>0$ we have $U=V$ there, and at such a contact point
$\dot U=\dot V$ while all earlier values are at most $U_n$. The bound on the delayed ratio in
\eqref{eq:select} follows from $U(\tau_n-d)\le V(\tau_n-d)\le V(\tau_n)=U_n$, since $V$ is
nondecreasing. This proves \eqref{eq:select} in both cases.

Let $t_n$ correspond to $\tau_n$. Since $\dot U=-U+h^2W'$, the identity \eqref{eq:maxintro} gives,
at every $x\in M_{t_n}$,
\begin{equation}\label{eq:fullQ}
\frac{h_n|b|^2}{\eta W_n}Q_\infty=1+\frac{\dot U(\tau_n)}{U_n}+\frac{h_n|b|^2}{2\eta}-\frac{h_n\sigma b^\perp\cdot F}{\eta W_n}.
\end{equation}
The last term tends to zero uniformly by \eqref{eq:bounded} and $W_n\to\infty$. Hence the lower
limit of the infimum of the left side over all maximizers is at least one.

For a fixed $0<\kappa\le1$ take $q_n=\kappa/h_n$ and $s_n=t_n-1/q_n$. For large $n$, $q_n\ge4$ and
$s_n\ge t_0$. In logarithmic time the earlier point is $\tau_n-d$, where $d=\log(1+1/\kappa)$.
Consequently,
\begin{equation}\label{eq:ratio}
\frac{W(s_n)}{W_n}=\frac{\kappa}{1+\kappa}\frac{U(\tau_n-d)}{U_n}\le\frac{\kappa}{1+\kappa}(1+o(1)).
\end{equation}
Multiplying \eqref{eq:tail} by $h_n|b|^2/(\eta W_n)$ and using \eqref{eq:ratio}, we obtain
\[
\sup_{x\in M_{t_n},\ R_n\le R\le R_0}\frac{h_n|b|^2}{\eta W_n}|Q_\infty-Q_R|\le C_0\frac{\kappa^2}{1+\kappa}+o(1).
\]
One factor of $\kappa$ comes from the logarithmic width of the outer annulus, the second from
evaluating the vorticity at $s_n$. Combining this estimate with \eqref{eq:fullQ} proves
\eqref{eq:direction}. The sequence $(t_n)$ was selected before $\kappa$ was fixed; the $o(1)$ terms
may depend on $\kappa$, but for each fixed $\kappa$ they vanish as $n\to\infty$, which is what
\eqref{eq:direction} asserts.
\end{proof}

\subsection{Exclusion of equality in the strain bound}\label{subsec:proofstrain}

\begin{proof}[Proof of Theorem~\ref{thm:strain}]
Set $c=\mu_*/\eta$. At differentiability times with $W>0$, evaluate \eqref{eq:material} at a
maximizer where $|b|^2=\mu(t)$. The damping term $-\tfrac12|b|^2\omega$ is nonpositive after
multiplication by $\sigma$, since $\sigma\omega=W\ge0$ there. The remaining magnetic term satisfies
$|b|^2Q_\infty\le\mu(t)A$ because $|Q_\infty|\le A$, as follows from the disk identity
\eqref{eq:disk} in the limit $R\to\infty$. Hence $W'\le C+\mu(t)A/\eta$, an inequality also valid at
differentiability times where $W=0$. For each $\varepsilon>0$ we have $\mu(t)/\eta\le c+\varepsilon$
sufficiently late. Integrating and using $Y\to\infty$ yields $\limsup W/Y\le c$. By \eqref{eq:Ybase},
\begin{equation}\label{eq:basicstrain}
\frac{Y'}{Y^2}\le\lambda c+o(1),\qquad \frac{1}{Y(t)}\le h(t)(\lambda c+o(1)).
\end{equation}
This proves the assertion for $c=0$, where $hY\to\infty$. For $c>0$, write $a=1/(\lambda c)$,
$Z(\tau)=h(t)Y(t)$ and $J=1/Z$. We have $\liminf Z\ge a$.

Suppose for a contradiction that $Z(\tau_n)\to a$ along some $\tau_n\to\infty$. We first show that
for each fixed $D>0$,
\begin{equation}\label{eq:flat}
\sup_{0\le v\le D}|Z(\tau_n+v)-a|\longrightarrow0.
\end{equation}
Indeed, $\dot J=J-Y'/Y^2\ge J-1/a-o(1)$. For all $\tau\ge\tau_n$ bound the error by
$\varepsilon_n\downarrow0$. The integrating factor gives
\[
J(\tau_n+v)\ge a^{-1}+e^v(J(\tau_n)-a^{-1})-\varepsilon_n(e^v-1).
\]
Together with $\limsup J\le1/a$, this proves \eqref{eq:flat}. The times in this argument need not be
the times chosen in the proof of Theorem~\ref{thm:direction}.

Fix $0<\kappa<\min(1,c_0)$, where $c_0$ is the constant in \eqref{eq:Ybase}. Then $q=\kappa/h<Y$ and
$s=t-h/\kappa$ is admissible in Lemma~\ref{lem:outer} for all sufficiently late times. Since
$W\le CY$,
\[
hW(s)\le C\frac{\kappa}{1+\kappa}Z(\tau-d),\qquad d=\log(1+1/\kappa).
\]
Using $\dot Z=-Z+h^2Y'$ in \eqref{eq:improve} and $W/Y\le c+o(1)$, we get
\begin{equation}\label{eq:delay}
\dot Z\le -Z+\lambda(c+o(1))Z(Z-\kappa)+C\kappa^2 Z(\tau-d)+o(1).
\end{equation}
The constant $C$ in front of the delayed value is independent of $\kappa$. Take $\kappa$ so small
that $C\kappa a<1/4$. With this choice fixed, use \eqref{eq:flat} for $D=d+1$. On
$[\tau_n+d,\tau_n+d+1]$ both $Z(\tau)$ and $Z(\tau-d)$ converge uniformly to $a$. Since
$\lambda ca=1$, the right-hand side of \eqref{eq:delay} is bounded above by
\[
-\kappa+C\kappa^2 a+o(1)\le-\kappa/2
\]
for all large $n$. Integrating on this unit interval contradicts \eqref{eq:flat} at its endpoints.
Hence $\liminf Z>a$. Removing the summand $h$ in $Z=h+h\int_{t_0}^t A$ proves \eqref{eq:strict}.
\end{proof}

\section{Consequences for local vorticity profiles}\label{sec:conseq}

\subsection{A test at a single maximizing point}\label{subsec:criterion}

Rotation by $\pi/2$ changes the sign of $\cos(2\theta)$. For $x\in M_t$ define the signed difference
\[
D(t,x,r,\theta)=\sigma\left(\omega(t,x+r e_\theta)-\omega(t,x+r e_{\theta+\pi/2})\right).
\]
Writing $\Theta=\{\theta\in[0,2\pi):\cos(2\theta)>0\}$ and pairing perpendicular directions in
\eqref{eq:moment} gives
\begin{equation}\label{eq:quarter}
Q_R(t,x)=\frac1{2\pi}\int_0^R\int_\Theta\cos(2\theta)D(t,x,r,\theta)\,d\theta\,\frac{dr}{r}.
\end{equation}
This identity leads to a sufficient condition in which the maximizing point may change arbitrarily
in time.

\begin{proof}[Proof of Corollary~\ref{cor:criterion}]
If $T$ were maximal, choose $\kappa$ with $C_0\kappa^2<\delta$ in Theorem~\ref{thm:direction}. At
the times in that theorem, \eqref{eq:threshold} contradicts \eqref{eq:direction}.
\end{proof}

For example, if at each such time the vorticity on a fixed-radius disk about one maximizer is
invariant under rotation by $\pi/2$ about that point, \eqref{eq:quarter} gives $Q_R=0$ for every
smaller radius. A quantitative alternative is the existence of $x_t\in M_t$ and a fixed $r_*>0$ such
that
\[
\frac{h(t)}{W(t)}\int_0^{r_*}\sup_\theta |D(t,x_t,r,\theta)|\,\frac{dr}{r}\longrightarrow0
\]
along times with $W>0$. This implies \eqref{eq:threshold} by the boundedness of $b$, and no
selection of a continuous path of maximizers is needed.

\subsection{Spatial oscillation at the selected times}\label{subsec:holder}

\begin{corollary}\label{cor:holder}
Under the assumptions of Theorem~\ref{thm:direction}, choose $x_n\in M_{t_n}$ with
$|b(t_n,x_n)|^2=\mu(t_n)$. For the same radii $R_n$ and $\alpha=1/4$, put
\[
D_n=\sup_{0<|y-x_n|<R_n}\frac{|\omega(t_n,y)-\omega(t_n,x_n)|}{|y-x_n|^\alpha}.
\]
If $\mu_*>0$, then for every sufficiently small fixed $\kappa>0$,
\begin{equation}\label{eq:local}
\liminf_n\frac{h_n}{\alpha}\log(1+D_n/W_n)\ge\kappa+\frac{\pi\eta}{2\mu_*}(1-C_0\kappa^2)>\frac{\pi\eta}{2\mu_*}.
\end{equation}
If $\mu_*=0$, the lower limit is infinite for each sufficiently small fixed $\kappa$.
\end{corollary}

\begin{proof}
On a circle of radius $r<R_n$ the absolute angular coefficient in \eqref{eq:moment} is bounded by
$\lambda\min(W_n,D_n r^\alpha)$. The second estimate follows by subtracting the center value.
Splitting the radial integral where the bounds agree gives
\[
|Q_{R_n}(t_n,x_n)|\le\lambda W_n\left(\frac1\alpha+\log^+\left(R_n(D_n/W_n)^{1/\alpha}\right)\right),
\]
where $\log^+s=\max(0,\log s)$ for $s>0$ and $\log^+0=0$.

Choose $\kappa$ with $C_0\kappa^2<1$, independently of $n$. Boundedness of $b$ and
\eqref{eq:direction} force both $\mu(t_n)$ and the logarithm to be positive for all large $n$.
Substitution of $R_n=R_0e^{-\kappa/h_n}$ yields
\[
\frac{h_n}{\alpha}\log(1+D_n/W_n)\ge\kappa-h_n\left(\frac1\alpha+\log R_0\right)+\frac{\eta(1-C_0\kappa^2-o(1))}{\lambda\mu(t_n)}.
\]
Taking the lower limit and using $\liminf 1/\mu(t_n)\ge1/\mu_*$, the linear term $\kappa$ dominates
the quadratic loss for small fixed $\kappa$ when $\mu_*>0$, which gives \eqref{eq:local}.
\end{proof}

\subsection{Strain averages on disks}\label{subsec:disk}

There is a direct way to evaluate the angular moment in terms of the velocity gradient. Use fixed
Cartesian axes, identify pairs of real numbers with complex numbers and put
\[
m_S=-S_{12}+iS_{11},\qquad (m_S)_R(x)=\frac{1}{\pi R^2}\int_{B_R(x)}m_S(y)\,dy.
\]
Since $S$ is symmetric and trace free, $|m_S|=\|S\|_{\mathrm{op}}$. Let $\varphi$ be the angle of
the chosen magnetic axis $e$ with the first coordinate axis. The disk identity of Mateu and Verdera
\cite{MV} for the Beurling transform gives
\begin{equation}\label{eq:disk}
Q_R(t,x)=\sigma\operatorname{Re}\left(e^{-2i\varphi}\left[m_S(t,x)-(m_S)_R(t,x)\right]\right).
\end{equation}
For completeness, let $\chi_R$ be the uniform probability density on $B_R(0)$. By radial symmetry
and $\Delta(G*\chi_R)=\chi_R$, the fundamental solution satisfies
\[
\nabla(G*\chi_R)(z)=\frac{z}{2\pi\max(R,|z|)^2}.
\]
The gradient is continuous across the circle, the Hessian is scalar inside and agrees with that of
$G$ outside. Thus averaging the kernel $e^{2i\arg z}/(2\pi|z|^2)$ of $m_S$ over a disk deletes
precisely its part inside the disk. Subtracting the average, rotating the axes and taking the signed
real part proves \eqref{eq:disk}. The argument first applies to smooth compactly supported vorticity
and extends by $L^2$ approximation and local H\"older continuity.

In particular, the lower bound in \eqref{eq:direction} tests a single component of the difference
between the strain at the center and its disk average. A strain that is constant across the disk
makes no contribution, regardless of its magnitude. Passing to the limit $R\to\infty$ in
\eqref{eq:disk} and using $m_S\in L^2$ gives $|Q_\infty|\le A$, a fact used in the proof of
Theorem~\ref{thm:strain}.

\subsection{Positive growth at a smooth maximum}\label{subsec:example}

The local term in \eqref{eq:maxintro} is dissipative. The following construction shows why its
presence alone does not give a maximum principle. It uses admissible smooth data for the coupled
system.

\begin{proposition}\label{prop:example}
For each fixed $\eta>0$ there are smooth compactly supported solenoidal initial fields with
$W(0)=1$, a unique maximizer of $|\omega_0|$ at the origin, $b_0(0)=(1,0)$ and $D_tb(0,0)=0$, for
which $W'(0+)$ is arbitrarily large.
\end{proposition}

\begin{proof}
Take a smooth radial cutoff $\chi$ equal to one on the unit disk and supported in $B_2(0)$. Let
$\phi$ be a nonzero real radial test function supported in $B_{1/2}(0)$ and put
$\check\phi(x)=\phi(-x)$. Define
\[
B(x)=\chi(x)\frac{x_1^4-x_2^4}{12},\qquad g=\frac{\phi*\check\phi}{\|\Delta\phi\|_2^2}.
\]
On the unit disk $\Delta B=x_1^2-x_2^2$, so $\Delta^2 B$ is supported in the annulus
$1\le|x|\le2$. The function $\Delta^2g$ is the normalized autocorrelation of $\Delta\phi$; its
absolute value attains one only at zero, by the equality case of Cauchy--Schwarz and compact
support. Radial symmetry gives $\partial_{11}\Delta g(0)=1/2$.

Fix $\varepsilon>0$ with $\varepsilon\|\Delta^2B\|_\infty<1$ and write $\rho_k=4^{-k}$. For a
positive integer $N$ define
\[
f(x)=\rho_{N+1}^4 g(x/\rho_{N+1})-\varepsilon\sum_{k=1}^N\rho_k^4 B(x/\rho_k).
\]
Set $u_0=\nabla^\perp\Delta f$ and
\[
b_0=\nabla^\perp\left[\chi(x)\left(-x_2+\frac{\nabla\partial_1 f(0)\cdot x}{\eta}\right)-\frac{\partial_1 f(x)}{\eta}\right].
\]
The biharmonic derivatives of the summands have disjoint supports, since
$\rho_k B(\cdot/\rho_k)$ is supported in the annulus $\rho_k\le|x|\le2\rho_k$ and
$2\rho_{k+1}=\tfrac12\rho_k<\rho_k$. Thus $\omega_0=\Delta^2f$ has the claimed unique absolute
maximum, with $\omega_0(0)=1$. Direct differentiation gives $b_0(0)=(1,0)$ and
$\eta\Delta b_0=-\partial_1u_0$ on the unit disk. The induction equation then gives
$D_tb(0,0)=0$.

We verify the computation of $W'(0+)$ and of $D_tb(0,0)$. Write
$A=\chi(-x_2+(\nabla\partial_1f(0)\cdot x)/\eta)-\partial_1f/\eta$, so that $b_0=\nabla^\perp A$.
Then $j_0=\operatorname{curl}b_0=\Delta A$, and on the unit disk, where $\chi\equiv1$,
\[
j_0=\Delta A=-\frac{\Delta\partial_1f}{\eta}=-\frac{\partial_1\Delta f}{\eta},\qquad
\eta\partial_1j_0(0)=-\partial_{11}\Delta f(0).
\]
Since $b_0(0)=e_1$ and $\eta D_t\omega=\eta\,b\cdot\nabla j$ at the maximum, \eqref{eq:curl} yields
\[
\eta W'(0+)=\eta\partial_1j_0(0)=-\partial_{11}\Delta f(0)=2\varepsilon N-\frac12.
\]
The last equality uses the disjoint supports: each summand contributes $2\varepsilon$ to
$-\partial_{11}\Delta f(0)$ and the correction from $g$ is $-\tfrac12$. For the material derivative,
$\eta\Delta b_0=-\partial_1u_0$ on the unit disk and $b_0(0)=e_1$ give
$\eta\Delta b_0(0)+b_0\cdot\nabla u_0(0)=-\partial_1u_0(0)+\partial_1u_0(0)=0$, so
$D_tb(0,0)=0$. Indeed, the first-order expansion of $\omega$ in the uniform norm and uniqueness of
the initial maximizer imply the right derivative formula; maximizers at positive times approach the
origin as $t\downarrow0$, and $\nabla\omega_0(0)=0$.
\end{proof}

\begin{remark}\label{rem:example}
Proposition~\ref{prop:example} shows that the signed angular term in \eqref{eq:maxintro} can drive an
increase of $W$ at a smooth maximum even though the local term is dissipative: the right derivative
$W'(0+)$ can be made arbitrarily large. The construction isolates this local mechanism and shows that
the growth of $W$ is a genuine dynamical effect of the coupled system. A finite-time singularity
combines this local growth with the small-scale concentration of Theorem~\ref{thm:direction} and the
accumulated strain of Theorem~\ref{thm:strain}.
\end{remark}


\begin{thebibliography}{10}

\bibitem{Ag}
L. Ag\'elas, \href{https://doi.org/10.2140/apde.2018.11.899}{Beyond the BKM criterion for the 2D
resistive magnetohydrodynamic equations}, \emph{Anal. PDE} \textbf{11} (2018), 899--918.

\bibitem{CW}
C. Cao and J. Wu, \href{https://doi.org/10.1016/j.aim.2010.08.017}{Global regularity for the 2D MHD
equations with mixed partial dissipation and magnetic diffusion}, \emph{Adv. Math.} \textbf{226}
(2011), 1803--1822.

\bibitem{CWY}
C. Cao, J. Wu and B. Yuan, \href{https://doi.org/10.1137/130937718}{The 2D incompressible
magnetohydrodynamics equations with only magnetic diffusion}, \emph{SIAM J. Math. Anal.} \textbf{46}
(2014), 588--602.

\bibitem{HP}
M. Hieber and J. Pr\"uss, \href{https://doi.org/10.1080/03605309708821314}{Heat kernels and maximal
$L^p$--$L^q$ estimates for parabolic evolution equations}, \emph{Comm. Partial Differential
Equations} \textbf{22} (1997), 1647--1669.

\bibitem{Jiu}
Q. Jiu, D. Niu, J. Wu, X. Xu and H. Yu, \href{https://doi.org/10.1088/0951-7715/28/11/3935}{The 2D
magnetohydrodynamic equations with magnetic diffusion}, \emph{Nonlinearity} \textbf{28} (2015),
3935--3955.

\bibitem{KP}
T. Kato and G. Ponce, \href{https://doi.org/10.1002/cpa.3160410704}{Commutator estimates and the
Euler and Navier--Stokes equations}, \emph{Comm. Pure Appl. Math.} \textbf{41} (1988), 891--907.

\bibitem{MV}
J. Mateu and J. Verdera, \href{https://doi.org/10.4310/MRL.2006.v13.n6.a10}{$L^p$ and weak $L^1$
estimates for the maximal Riesz transform and the maximal Beurling transform}, \emph{Math. Res.
Lett.} \textbf{13} (2006), 957--966.

\bibitem{Stein}
E. M. Stein, \emph{Singular Integrals and Differentiability Properties of Functions}, Princeton
Mathematical Series, vol. 30, Princeton University Press, Princeton, NJ, 1970.

\bibitem{WZZ}
J. Wu, J. Zhao and D. Zhou, \href{https://doi.org/10.1016/j.jde.2025.113835}{Localized and
non-localized non-blowup criteria for the 2D resistive MHD equations}, \emph{J. Differential
Equations} \textbf{453} (2026), part 2, Paper No. 113835.

\bibitem{YZ}
B. Yuan and J. Zhao, \href{https://doi.org/10.1016/j.nonrwa.2017.10.006}{Global regularity of 2D
almost resistive MHD equations}, \emph{Nonlinear Anal. Real World Appl.} \textbf{41} (2018), 53--65.

\end{thebibliography}
\end{document}